\documentclass[preprintnumbers,amsmath,amssymb]{amsart}
 \usepackage{amsmath,amssymb}
 \usepackage{color}
 \usepackage{graphicx}
 \usepackage{epsfig}
 \usepackage{epstopdf,hyperref}
 \usepackage{ragged2e}
 \usepackage{mathrsfs}
\usepackage{amsthm}
\usepackage{bm}
\newtheorem{corollary}{Corollary}[section]
\newtheorem{remark}{Remark}[section]

\newtheorem{theorem}{Theorem}[section]
\newtheorem{proposition}{Proposition}[section]
\newtheorem{lemma}{Lemma}[section]

\begin{document}

\title{Existence of finite-time blow-up and global solutions of the defocusing Ablowitz-Ladik equation}

\author{Dirk Hennig}
	\address{\normalfont Department of Mathematics,  University of Thessaly, 35100, Lamia, Greece}
    \email{dirkhennig@uth.gr}

\begin{abstract}
For the completely integrable defocusing Ablowitz-Ladik (AL) equation on the infinite lattice $\mathbb{Z}$ the existence of dynamical regimes for which the solutions either blow up in finite time, or exist globally and are unbounded, or approach asymptotically the unique stationary state on the unit circle.
is established.
To this end, we investigate the behavior of the solutions of the  Cauchy problem, when initially one unit has modulus greater than one (without loss of generality chosen as $|u_0(0)|>1$) and for all other units holds $|u_{n\neq 0}|<1$.
Four different subsets associated with these initial data are identified from which the above mentioned dynamical scenarios emanate. We stress that, as none of the units is in the stationary state,  the {\it interactive} character of the AL lattice  as a system of coupled units exchanging excitation energy between them, is maintained.
\end{abstract}

\maketitle

\section{Introduction}

 We study the dynamics of
 the completely integrable {\it defocusing} Ablowitz-Ladik (AL) equation on the infinite lattice  $\mathbb{Z}$ \cite{AL1},\cite{AL2},
 \begin{equation}\label{eq:al}
 i \frac{du_n}{dt}= (u_{n+1}-2u_n+u_{n-1})- |u_n|^2  (u_{n+1}+u_{n-1}), \quad n\in \mathbb{Z}, \ t\in\mathbb{R}
 \end{equation}
 where the imposed boundary conditions include:

 (BC1) zero boundary conditions at infinity,\\
 \hspace*{0.4cm}(BC2) nonzero boundary conditions at infinity.

 \vspace*{0.3cm}

 In particular, the case of a nonzero background is expressed in terms of the following nonzero boundary conditions at infinity:
 \begin{equation}
 \lim_{n\to \pm \infty} u_n(t)
 =
 e^{2i q_0^2 t} u_\pm \ \text{ where } u_\pm \in \mathbb C \text{ are constants such that } |u_\pm| = q_0>0.\nonumber
 \end{equation}

\vspace*{0.3cm}

System (\ref{eq:al}) can be derived from the Hamiltonian
\begin{equation}
H=-\sum_n(u_{n+1}\overline{u}_n+c.c.),\nonumber
\end{equation}
with the deformed  Poisson bracket $\{u_n,\overline{u}_m\}=(1-|u_0|^2)\delta_{m,n}$, $\{u_0,u_n\}=\{\overline{u}_m,\overline{u}_n\}$.
The equations of motion are then given by $\dot{u}_n=\{H,u_n \}=(1-|u_n|^2)\partial H/\partial \overline{u}_n$.

The  energy $H(t)=H(0)$ is a conserved quantity during the life span of the solutions. In addition, if $|u_n(0)|<1$ for all $n\in \mathbb{Z}$, then for the system (\ref{eq:al})  quantity $P(t=)=\sum_n\ln(1-|u_n(t)|^2)=P(0)=\sum_n\ln(1-|u_n(0)|^2)$ is conserved too.It needs to be stressed that, compared with the study in \cite{preprint}, in the current work, by imposing initial data,  the  original {\it interactive} character of the AL lattice  as a system of coupled units exchanging excitation energy between them, is maintained.

\vspace*{0.5cm}

The study in  \cite{preprint} established the occurrence of blow-up in finite time in the dynamics of the completely integrable defocusing AL equation (\ref{eq:al}). To this end,
for special initial data
\begin{equation}
 |u_0(0)|>1, |u_{\pm 1}(0)|= 1,\label{eq:specialic}
\end{equation}
explicit singular solutions, termed {\it fundamental singular solutions $u^s$},  on both infinite and finite lattices that blow-up in finite time were constructed. (Using  the spatial shift invariance of the lattice system one may assume without loss of generality the central unit to be the one with modulus greater than one.)  Since the units at sites $n=\pm 1$ are in the stationary state, i.e. $u_{\pm 1}(t)=u_{\pm 1}(0)$,  the unit at the central site of the lattice is effectively decoupled. Especially, the influence of $u_{\pm 1}(0)$ on the dynamics of $u_0(t)$ reduces to that of a static force. Hence, then one considers the dynamics of a single unit "driven" by a static force.  That is why there is no need to make assumptions on the initial data for the units at sites $|n|>1$.
Then  utilizing the constructed class of singular solutions as subsolutions for the general
problem, with Theorem $3$ in \cite{preprint}, it is proven that for $y(0)=Im((u_{-1}(0)+u_{1}(0))\overline{u}_0(0))<0$ blow-up in finite time of the solutions dominates the dynamics of the defocusing Ablowitz-Ladik equation. Notably,  the associated exact blow-up times were determined as well. Furthermore,  for $y(0)>0$ solutions, emanating from initial
data with an arbitrarily large single-site excitation outside the unit circle that exist globally in time were constructed. The modulus of these solutions approach asymptotically the (single) equilibrium state situated on the unit circle.

In this context notice, that blow-up in finite time of a solution  requires the corresponding  initial data to be outside the unit circle, i.e. $|u_0(0)|>1$ \cite{preprint} as solutions to initial conditions in the interior (exterior) of the
unit circle remain there during their respective time of existence. That is, the unit circle constitutes a separatrix for the dynamics  \cite{preprint}. Hence, inside the unit circle solutions exist globally whereas solutions on the outside of the unit circle may experience collapse.

On the one hand, globally existing  analytical solutions of the defocusing AL equation with non-zero boundary conditions are known such as classes of Kuznetsov-Ma (KM) rogue wave solutions, Akhmediev breathers
or solitons on a nonzero background greater than one. These solutions are the product of analytical constructions facilitating  the  Grammian method \cite{OY14} or the inverse scattering transform \cite{OP19}, \cite{BCK+25}, \cite{CP26}. Their global existence is remarkable in as much as  all of these non-singular solutions $u(t)$ are characterized by  initial data outside the closed unit ball of $l^\infty$, a fact for which Theorem $3$ in \cite{preprint} establishes  that for  initial data with $||u(0)||_{l^\infty}> 1$, global existence of the solutions seems to be rather the exception as finite-time blow-up of the solutions seems to be the rule.

On the other hand, the class of solutions to the defocusing AL equation  on
an arbitrarily large background contains also analytical solutions $u(t)$  with  $||u(0)||_{l^\infty} > 1$ that experience blow-up in finite time. Among them are  singular KM breathers and Akhmediev breathers \cite{OY14}, \cite{OP19}, \cite{BCK+25}, \cite{CS24}.

The present study further elaborates on this dichotomy between global existence and blow-up in finite time in the dynamics of the defocusing AL lattice. We go beyond the work in \cite{preprint} in the sense that here we consider, as in \cite{preprint}, initial data for which one unit has modulus greater that one, however, unlike in \cite{preprint} its adjacent units are not constraint to the stationary state. More precisely, we treat initial data,
\begin{equation}
 |u_0(0)|>1, |u_{n\ne 0}(0)|< 1,\,\, n\in \mathbb{Z}.\label{eq:generalic}
\end{equation}
We underline, as none of the units is in the stationary state energy exchange along the entire lattice is possible fully maintaining the dynamical character of the AL system.

Concerning the $T_{max}<\infty$ versus $T_{max}=\infty$ dichotomy, we present criteria differentiating  initial data from which
there emerge solutions that are either singular, or unbounded,  or asymptotically approach the equilibrium state on the unit circle extending the study in \cite{preprint}.
As  will be demonstrated in what follows, even for initial data (\ref{eq:generalic} blow-up in finite time respectively equilibration due to convergence to the steady state on the unit circle, can directly be analytically established without taking a  "detour" via  the concept of fundamental singular solutions.
The work in  \cite{preprint} reports  on two scenarios, namely 1) if $y(0)<0$, then all solutions $|u_0(t)|$, emanating from the special initial data (\ref{eq:specialic}) blow up in finite time, and, 2)  if $y(0)>0$, then $|u_0(t)|$ approaches asymptotically the stationary state on the unit circle.

We will be showing that from the initial data  (\ref{eq:generalic}) ensues a much richer dynamics compared to the study in \cite{preprint}.
In fact, depending  on the sign of the quantity $y(0)$, and its relative to those of $\dot{y}(0)$ (the latter determined  by the right side of (\ref{eq:neighbors}), the set of  initial data (\ref{eq:generalic}) can be divided into four regions  from which distinct dynamical regimes evolve. To be precise, we prove:
\\
\\
(1) If $y(0)<0$, and $y(0)<\dot{y}(0)$, then all solutions emanating from the  initial data (\ref{eq:generalic}) exist globally. Moreover, they grow exponentially fast and  are unbounded, i.e. $\lim_{t\rightarrow \infty}|u_0(t)|=\infty$.
\\
\\
(2) If $y(0)<0$ and $y(0)>\dot{y}(0)$, then all solutions emanating from the initial data (\ref{eq:generalic})  blow up in finite time, i.e. there exists a $0<T_{max}<\infty$ such that $\lim_{t\rightarrow T_{max}}|u_0(t)|=\infty$.
\\
\\
(3) For initial data (\ref{eq:generalic}) satisfying $y(0)>0$, and $y(0)<\dot{y}(0)$ the solutions exist globally and convergence to the equilibrium state, i.e. $\lim_{t\rightarrow \infty}|u_0(t)|=1^+$.
\\
\\
(4) For  initial data (\ref{eq:generalic}) satisfying $y(0)>0$, and $y(0)<\dot{y}(0)$  the  solutions exhibit blow-up in finite time, i.e. $\lim_{t\rightarrow T_{max}}|u_0(t)|=\infty$. Interestingly, in an initial stage $|u_0(t)|$ approaches the stationary state on the unit circle, only to turn around at a certain time to increase beyond limits. That is, in comparison with  the direct collapse reported above in (2), blow-up in finite time is delayed.
\\
\\
We emphasize that our  initial data (\ref{eq:generalic}) allow for interactions between the unit outside the unit circle with its neighbors as opposed to the rather special (restricted) initial data, $|u_0(0)|>1, |u_{\pm 1}(0)|= 1$,
 considered in \cite{preprint} effectively decoupling the unit at site $0$ from the  the lattice system.
 As explained in \cite{preprint}, the seemingly curious circumstance that the solution at site $0$ nevertheless collapses respectively approach the  equilibrium state, can be explained by the inherent energy exchange between the two degrees of freedom  internal of each unit of the lattice. In more detail, for the constructed class of initial data in \cite{preprint}, radial and angle variable $u_0=r_0\exp(i\theta_0)$ evolve by construction such that
the angular degree of freedom (d.o.f.) deposits its energy into the radial d.o.f. with the effect that $r_0(t)$ eventually collapses at a finite time.
Regarding the asymptotic approach of the steady state on the unit circle, the  energy redistribution takes place in the opposite direction, that is, the angular d.o.f. gains energy at the expense of the radial one.

\vspace*{0.5cm}


To collate our results in statements, we have:

\begin{theorem}\label{theorem:blow-up}{\bf Unbounded solutions and solutions exhibiting finite-time blow-up}

Assume
 \begin{eqnarray}
 |u_0(0)|&>&1,\nonumber\\
 |u_{n\neq 0}(0)|&<& 1,\,\,\,n\in \mathbb{Z},\nonumber\\
 y(0)&<&0.\nonumber
 \end{eqnarray}

 Then the solutions $|u_0(t)|\in C^1([0,T_{max});\mathbb{R}_+)$  grow exponentially fast according to
\begin{eqnarray}
|u_0(t)|^2&\ge& 1+ \left(|u_0(0)|^2-1\right)\exp\left(2|y(0)|t \right).\label{eq:claimgrowth}
\end{eqnarray}

Furthermore,

(i) if
\begin{equation}
y(0)>\dot{y}(0),\nonumber
\end{equation}
then $T_{max}<\infty$ and the solutions $|u_0(t)|\in C^1([0,T_{max});\mathbb{R}_+)$
blow up in finite time, i.e.
\begin{equation}
 \lim_{t\rightarrow T_{max}}|u_0(t)|=\infty,\nonumber
\end{equation}
and,

(ii)
if
\begin{equation}
y(0)<\dot{y}(0),\nonumber
\end{equation}
then $T_{max}=\infty$ and the solutions  $|u_0(t)|\in C^1([0,T_{max});\mathbb{R}_+)$
are unbounded, i.e.
\begin{equation}
 \lim_{t\rightarrow \infty }|u_0(t)|=\infty,\nonumber
\end{equation}

\end{theorem}

\vspace*{0.5cm}

\begin{theorem}\label{theorem:alternative}{\bf Existence of globally existing solutions with $\lim_{t \rightarrow \infty}|u_0(t)|=1^+$ and solutions exhibiting collapse, i.e. $T_{max}<\infty$ and $\lim_{t\rightarrow T_{max}}|u_0(t)|=\infty$.}

Assume
 \begin{eqnarray}
 |u_0(0)|&>&1,\nonumber\\
 |u_{\pm 1}(0)|&<& 1,\nonumber\\
y(0)&>&0.\nonumber
 \end{eqnarray}

(i) If
\begin{equation}
y(0)<-\dot{y}(0),\nonumber
\end{equation}
then the solutions $|u_0(t)|\in C^1([0,T_{max});\mathbb{R}_+)$
blow up in finite time, i.e. $T_{max}<\infty$ and
\begin{equation}
 \lim_{t\rightarrow T_{max}}|u_0(t)|=\infty.\nonumber
\end{equation}

(ii) If
\begin{equation}
y(0)>-\dot{y}(0),\nonumber
\end{equation}
then the solutions $|u_0(t)|\in C^1([0,T_{max});\mathbb{R}_+)$ exist globally, and are decaying with asymptotic behavior
\begin{equation}
 \lim_{t\rightarrow \infty}|u_0(t)|=1^+.\nonumber
\end{equation}
The following lower bound on the exponential decay holds true
\begin{equation}
    |u_0(t)|^2\ge1+(|u_0(0)|^2-1)\exp\left(-2y(0) t\right).\nonumber
\end{equation}

\end{theorem}

\vspace*{0.5cm}

The next section concerns the functional setting and existence of solutions to the Cauchy problem with initial data in $l^\infty$ and $l^2$ respectively.
Afterwards, in Section \ref{section:properties} we study properties of the solutions that turn out to be instrumental for the proofs of the above Theorems. Finally, in Sections \ref{section:collapse} and \ref{section:alternative} we provide the proofs of  Theorems \ref{theorem:blow-up} and \ref{theorem:alternative}, respectively.

\section{Preliminaries}

For a functional setting, accounting for the  boundary conditions (BC1) and (BC2) listed above, an appropriate   choice is the space $l^\infty$ of uniformly bounded sequences \cite{preprint}.
The local well-posedness for  arbitrary initial data  $l^\infty$  has been established in Theorem $1$ in \cite{preprint}. Moreover, for initial data satisfying $||u(0)||_{l^\infty}\le 1$, Theorem $2$ in \cite{preprint} guarantees the global existence of solutions regardless of the imposed boundary conditions (BC1) and (BC2) listed above.

So far we have not made any assumption on the spatial decay of the solutions.
However, when one considers for zero boundary conditions, $\lim_{|n|\rightarrow \infty}|u_n|=0$, the standard functional (Hilbert) space $l^2$, the local well-posedness of the initial value problem of the AL equation (\ref{eq:al}) in the
case of initial data $u(0) \in l^2$ is readily established using standard methods for the Cauchy problem in Hilbert spaces by means of a  contraction mapping  argument.
If $|u_n(0)|< 1$ for all $n\in \mathbb{Z}$, the global existence in $l^2$  can be verified exploiting the conservation of $P(t)=\sum_n\ln(1-|u_n(t)|^2)=P(0)=\sum_n\ln(1-|u_n(0)|^2)$.

Based on the fact that $|u_n(0)|\le 1$ then $|u_n(t)|\le 1$ (cf. Theorem $2$ in \cite{preprint} and  Lemma \ref{lemma:unitcircle}) below,
we present an upper bound for the $l^2-$norm of the solutions.

\begin{proposition}
 Assume that
 \begin{equation}
  |u_n(0)|<1,\,\,\,\forall n\in \mathbb{Z}.\nonumber
 \end{equation}
 Then  for associated solutions of the Cauchy problem for the defocusing AL equation (\ref{eq:al}) with initial data $u(0)\in l^2$, there holds the estimate
 \begin{equation}
  \left\|u(t)\right\|_{l^2}^2\le 1-\exp(-P(0)).\label{eq:Pl2}
 \end{equation}
\end{proposition}

\vspace*{0.3cm}

\begin{proof}
 Facilitating that for $0<x<1$, the function $f:\,\mathbb{R}_+\mapsto \mathbb{R}_+,\,\,x\mapsto \ln(1-x)$ is continuous and bijective, one expresses
 \begin{equation}
  P=-\sum_n\ln(1-|u_n|^2)=\sum_n|\eta_n|^2.
 \end{equation}

 Using the continuous embeddings (\ref{eq:embeddings}) for $p=2$and $q=2k$, we  derive the bound:
 \begin{eqnarray}
\left\|u\right\|_{l^2}^2&=&\sum_n|u_n|^2=\sum_n\left(1-\exp\left(-|\eta_n|^2\right) \right)\nonumber\\
&=&\sum_n\left(1-\frac{1}{\sum_{k=0}^\infty \frac{|\eta_n|^{2k}}{k!}}\right)=-\sum_n\frac{1}{\sum_{k=1}^\infty \frac{|\eta_n|^{2k}}{k!}}\nonumber\\
&\le&  -\frac{1}{\sum_n\sum_{k=1}^\infty \frac{|\eta_n|^{2k}}{k!}}=-\frac{1}{\sum_{k=1}^\infty\frac{1}{k!} \sum_n |\eta_n|^{2k}}\nonumber\\
&\le&-\frac{1}{\sum_{k=1}^\infty\frac{1}{k!} \left(\sum_n |\eta_n|^{2}\right)^k}=-\frac{1}{\sum_{k=1}^\infty\frac{1}{k!} P^k}\nonumber\\
&=&1-\frac{1}{\sum_{k=0}^\infty\frac{1}{k!} P^k}=1-\exp(-P).\nonumber
\end{eqnarray}

Since $P(t)=P(0)$ we conclude
\begin{equation}
 \left\|u(t)\right\|_{l^2}^2\le 1-\exp(-P(0)),\nonumber
\end{equation}
finishing the proof.
\end{proof}

\vspace*{0.3cm}

Recalling the continuous embeddings
 \begin{equation}
  l^p\subset l^q,\,\,\,|| u||_{l^q}\le || u||_{l^p},\,\,\,1 \le p\le q \le \infty,\label{eq:embeddings}
\end{equation}
we infer from (\ref{eq:Pl2}) that $||u(t)||_{l^\infty}\le 1-\exp(-P(0))$.

\vspace*{0.3cm}

Regarding  initial data (\ref{eq:generalic}) for which $||u(0)||_{l^\infty}>1$, subsequently we will be proving  the global existence of solutions in two cases, namely when $\dot{y}(0)<y(0)<0$ and $y(0)>\dot{y}(0)>0$.

\vspace*{0.5cm}

\section{Properties of the solutions}\label{section:properties}

For the evolution of $|u_0(t)|^2$, governed by the equation
\begin{equation}
 \frac{d}{dt}|u_0|^2=2Im\left((u_{1}+u_{-1})\overline{u}_0\right)(1-|u_0|^2)=2y(1-|u_0|^2),\nonumber
\end{equation}
the sign of  $y=Im\left((u_{1}(t)+u_{-1}(t))\overline{u}_0(t)\right)$ plays a vital role. Notably, by the next lemma one has that its derivative with respect to time is always negative regardless of its initial value $y(0)$.

For the ease of notation we use then
\begin{equation}
 x=|u_0|^2.
\end{equation}

\begin{lemma}\label{lemma:noturn}
Assume
\begin{eqnarray}
(x(0))^{1/2}=|u_0(0)|&>&1,\nonumber\\
|u_{n \pm 1}(0)|&\le& 1,\nonumber\\
y(0)&\neq & 0.\nonumber
\end{eqnarray}

There holds
\begin{equation}
\frac{d}{dt}y(t)=\dot{y}(t)<0\,\,\, {\text{for}}\,\,\, 0\le t<T_{max}.\nonumber
\end{equation}
\end{lemma}

\vspace*{0.5cm}

\begin{proof}
We obtain after some straightforward calculations for the derivative of $y$ with respect to time
\begin{eqnarray}
 \frac{dy}{dt}
 &=&G(u_{\pm 1},u_0,u_{\pm 2})=2\left(|u_1+u_{-1}|^2 (1-x) -(1-|u_1|^2)\left[x+Re\left(\overline{u}_{2}u_0\right)\right]\right.\nonumber\\
&-&\left.(1-|u_{-1}|^2)\left[x+Re\left(\overline{u}_{-2}u_0\right)\right]\right).\label{eq:neighbors}
\end{eqnarray}

We consider now separately the terms on the right side of (\ref{eq:neighbors}).

\noindent 1) Since $x>1$ for $t\in [0,T_{max})$, there holds $|u_1+u_{-1})|^2(1-x)<0$.

\noindent 2) For $-(1-|u_{\pm 1}|^2)\left(x+Re\left(\overline{u}_{\pm 2}u_0\right)\right)$ we estimate
\begin{equation}
 x+Re\left(\overline{u}_{\pm 2}u_0\right)\ge x-|Re(\overline{u}_{\pm 2}u_0)|\ge x^{1/2}(x^{1/2}-|u_{\pm 2}|)> 0.\nonumber
\end{equation}
As $|u_{n\neq 0}|\le 1$ we have
\begin{equation}
 -(1-|u_{\pm 1}|^2)\left(x+Re\left(\overline{u}_{\pm 2}u_0\right)\right)\le   0.\nonumber
\end{equation}
In summary, the right side of (\ref{eq:neighbors}) is  negative for $t\in [0,T_{max})$, that is,
\begin{equation}
 \frac{d}{dt}y(t)<0,\,\,\,0\le t<T_{max}.\nonumber
\end{equation}
\end{proof}

\vspace*{0.5cm}

We show that the solution curves of $x(t)$  are convex, a feature that turns out to be crucial for our coming proofs.

\begin{proposition}\label{proposition:convex}
Let the assumptions of Lemma \ref{lemma:noturn} hold.

The solution curves $x(t)\in C^1(\mathbb{R}_+;\mathbb{R}_+)$ to
\begin{equation}
 \frac{dx}{dt}=2y(1-x)\label{eq:u0}
\end{equation}
are convex.
\end{proposition}

\begin{proof}
 Differentiating (\ref{eq:u0}) with respect to time gives
 \begin{eqnarray}
  \frac{d^2x}{dt^2}&=&2\left(\frac{dy}{dt}-2y^2 \right)(1-x).\label{eq:d2}
 \end{eqnarray}
 As by Lemma \ref{lemma:noturn} $\frac{dy}{dt}=\dot{y}<0$  and $x(t)>1$ for $0\le t<T_{max}$, the right side of (\ref{eq:d2}) is positive and the proof is complete.
\end{proof}

\begin{remark}
As for the right side of (\ref{eq:d2}) holds
\begin{equation}
 \left| \left(\dot{y}(t)-2y^2(t) \right)(1-x(t))\right|<\infty, \,\,\,0\le t<T_{max},
\end{equation}
one has $u\in C^2([0,T_{max});l^\infty)$.
\end{remark}

\vspace*{0.5cm}

\begin{corollary}\label{corollary:convex}
The repercussions of convexity of $x(t)$ are as follows:
$x(t)$ does not perform oscillations. If $x(t)$ possesses an extremum then it is its global minimum.

\noindent Furthermore,\\

(i) For $y(0)<0 \Leftrightarrow \dot{x}(0)>0$,
due to $\dot{y}(t)<0$ for $0\le t <T_{max}$, there holds $y(t)<0\Leftrightarrow \dot{x}(t)>0$. If $T_{max}=\infty$, then $x(t)\rightarrow \infty$ as $t\rightarrow \infty$ and if $T_{max}<\infty$ then the solutions collapse in finite time.\\

(ii) For $y(0)>0\Leftrightarrow \dot{x}(0)<0$, by continuity there exists $t_1>0$ so that $\dot{x}(t)<0$ for $0\le t<t_1$. Then either $t_1=\infty$, i.e. global existence of solutions, with $x(t)\rightarrow 1^+$ and $\dot{x}(t)\rightarrow 0^-$ as $t$ goes to infinity (i.e. $x(t)$  cannot  reverse its direction of motion), or there exists a $t_2>0$ such that $\dot{x}(t_2)=0$ and $\dot{x}(t)>0$ for $t_2<t<T_{max}$ (i.e. $x(t)$ reverses its direction of motion). We underline that then due to convexity of $x(t)$ another change of direction is not possible.    If $T_{max}=\infty$, then $x(t)\rightarrow \infty$ as $t\rightarrow \infty$ and if $T_{max}<\infty$ then the solutions blow up in finite time.
\end{corollary}

\vspace*{0.5cm}

Next, we  prove, as an alternative to the proof of Theorem $4$ in \cite{preprint}, that solutions to initial conditions outside (inside) the unit circle, $|u_n(0)|>1$ ($|u_n(0)|<1$) stay outside (inside) the unit circle (as long as they exist in case of $|u_n(0)|>1$).
We use the notation $x_n=|u_n|^2$ and $y_n=Im((u_{n+1}+u_{n-1})\overline{u}_n)$.

\begin{lemma}\label{lemma:unitcircle}
 If $x_n(0)>1$ ($x_n(0)<1$), then $x_n(t)>1$ ($x_n(t)<1$) for $0\le t<T_{max}$.
\end{lemma}

\begin{proof}
 We have
 \begin{equation}
  \dot{x}_n=2(1-x_n)y_n.\label{eq:separatrix}
 \end{equation}
 Let $x_n(0)>1$. By continuity there exists a $t_1>0$ such that $x_n(t)>1$ for $t\in[0,t_1)$. Eq.\,(\ref{eq:separatrix}) is equivalent to
 \begin{equation}
  \frac{d}{dt}\ln(x_n-1)=-2y_n,\,\,\,t\in [0,t_1).\nonumber
 \end{equation}
Integrating the last equation, we obtain
\begin{equation}
 x_n(t)=1+(x_n(0)-1)\exp\left(-2\int_0^ty_n(\tau)d\tau \right)>1\,\,{\text{for}}\,\,t\in [0,t_1).\nonumber
\end{equation}
Clearly, the interval of existence of the solutions can be extended to $t\in [0,T_{max})$.  Therefore,  if $x_n(0)>1$, then
\begin{equation}
 x_n(t)>1\,\,\,{\text{for}}\,\,0\le t<T_{max}.\nonumber
\end{equation}
Analogously, for  $x_n(0)<1$ we get
\begin{equation}
 x_n(t)=1-(1-x_n(0))\exp\left(-2\int_0^ty_n(\tau)d\tau \right)<1\,\,{\text{for}}\,\,t\in [0,T_{max}),\nonumber
\end{equation}
and the proof is complete.
\end{proof}

\vspace*{0.3cm}

\begin{remark}
 In conclusion, solutions for initial data $x_n(0)\neq 1$ never cross the unit circle, i.e. $x_n(0)\neq 1 \Rightarrow x_n(t) \neq 1$ for $0\le t <T_{max}$.
 Only  asymptotically the solutions may approach the unit circle, i.e. $\lim_{t\rightarrow \infty}x_n(t)=1^{+}$ if $x_n(0)>1$ respectively $\lim_{t\rightarrow \infty}x_n(t)=1^{-}$ if $x_n(0)<1$. On the unit circle lie the stationary solutions $x_n(t)=1$  separating solutions that remain bounded for all times, $x_n(t)<1$, from solutions $x_n(t)>1$,  that {\it may} experience blow up in finite time. That is $x_n(0)<1$ is sufficient for permanent boundedness of the corresponding solutions, whereas $x_n(0)>1$ is necessary that the associated solutions may blow-up in finite time.
\end{remark}

\vspace*{0.5cm}

Now we explore the influence of the sign of the initial value $y(0)$ on the initial value of the  curvature $\ddot{y}(0)$ of the solution curve $y(t)$.

\begin{lemma}\label{lemma:ddotypos}
Assume
\begin{eqnarray}
(x(0))^{1/2}=|u_0(0)|&>&1,\nonumber\\
|u_{n\pm 1}(0)|&\le& 1.\nonumber
\end{eqnarray}

 If $y(0)>0$, then $\ddot{y}(0)>0$ and If $y(0)<0$, then $\ddot{y}(0)<0$.
 \end{lemma}


 \begin{proof}
 $y(0)>0$ implies $\dot{x}(0)<0$. Hence, there exists an interval $[0,t_1)$ (at least) during which $\dot{x}(t)<0$.

As $\dot{x}(t)<0$, (at least) in the interval $[0,t_1)$,
 it follows that $x(t)$ decreases.  This means that the curvature of $\ln(x(t)-1)$ and $x(t)$ respectively, (both being convex) decreases too. In turn, by Eq.\,(\ref{eq:dlnx}),  $\dot{y}(t)$ increases for $0<t<t_1$. Recalling that a function is convex if and only if its derivative increases, we conclude that $y(t)$ is convex (at least) in the interval $[0,t_1)$.  Hence, $\ddot{y}(t)>0$ (at least) for $0\le t<t_1$.

 The proof that if  $y(0)>0$, then $\ddot{y}(0)>0$, proceeds in a similar manner.
\end{proof}

\vspace*{0.3cm}

\begin{remark}\label{remark:alternative}
$\ddot{y}(t)>0$ for (at least) $t\in [0,t_1)$ together with the fact that $\dot{y}(t)<0$ for $0\le t<T_{max}$ forces $\dot{y}(t)$ to be concave for (at least) $t\in [0,t_1)$.
Then, $\dot{y}(t)$  either

(i) attains its global maximum at some time $t=t_0<\infty$, or

(ii) $T_{max}=\infty$, $\lim_{t\rightarrow \infty}y(t)=y_\infty>0$, and $\lim_{t\rightarrow \infty}\dot{y}(t)=0^-$.
\end{remark}

Subsequently we will be  elucidating the scenarios (i) and (ii).

\vspace*{0.3cm}

Furthermore, for our proofs we need as prerequisites the following two statements (Proposition \ref{proposition:inflzero} and Lemma \ref{lemma:alternative1}) related to the features of $y(t)$:

\begin{proposition}\label{proposition:inflzero}
 Assume
\begin{eqnarray}
(x(0))^{1/2}=|u_0(0)|&>&1,\nonumber\\
|u_{\pm 1}(0)|&\le& 1,\nonumber\\
y(0)&\neq & 0.\nonumber
\end{eqnarray}
 $y(t)$ possesses an inflection point at $t=\tilde{t}$, if and only if it is has a zero at $t=\tilde{t}$.
 \end{proposition}


\begin{proof}

\vspace*{0.3cm}

$\Rightarrow$

$y(t)$ has a zero at $t=t_0$, i.e.,  $y(t_0)=0$ implying $\dot{x}(t_0)=0$. Hence, $x(t)$, being convex,  possesses its (global) minimum at $t=t_0$ which is tantamount to that the  curvature $\ddot{x}(t)$ is minimal at $t=t_0$.

From (\ref{eq:u0})  we derive
 \begin{equation}
  -y=\frac{1}{2}\frac{d}{dt}\ln\left(x-1\right),\,\,\,\,\,0\le t<T_{max},\label{eq:ylnx}
  \end{equation}
 which further gives,
 \begin{equation}
  -\dot{y}=\frac{1}{2}\frac{d^2}{dt^2}\ln\left(x-1\right)>0,\,\,\,\,\,0\le t<T_{max}.\label{eq:dlnx}
 \end{equation}

At the same time as $\ddot{x}(t)$ is minimal, $d^2(\ln(x(t)-1))/dt^2$ attains its (global) minimum at $t=t_0$, so that according to
(\ref{eq:dlnx}) $\dot{y}(t)|_{t=t_0}$ is the (global) maximum of  $\dot{y}(t)$. The latter implies $\ddot{y}(t)|_{t=t_0}=0$, that is, $y(t)$ possesses an inflection point at $t=t_0$.

\vspace*{0.3cm}

$\Leftarrow$

 $y(t)$ has an inflection point at $t=t_i$, i.e. $\ddot{y}(t_i)=0$. Therefore, $\dot{y}(t)$ is maximal at $t=t_i$.
Notice that by  Eq.\,(\ref{eq:dlnx}), $\ln(x(t)-1)$ is convex so that its curvature, and thus that of $x(t)$ also, attains its (global) minimum at $t=t_i$. Then,  the convexity of $x(t)$ implies $\dot{x}(t)<0$ for $0\le t<t_i$ and $\dot{x}(t)>0$ for $t_i< t<T_{max}$. Thus, $\dot{x}(t)|_{t=t_i}=0$ implying $y(t_i)=0$.

The convexity of $x(t)$ rules that $\dot{x}(t)$, and thus $y(t)$, can possess only a single zero. From the uniqueness of the zero of $y(t)$ we conclude $\tilde{t}=t_i=t_0$, finishing the proof.

 \end{proof}

\vspace*{0.5cm}

\section{Unbounded solutions and solutions collapsing in finite time}\label{section:collapse}

 In this section we provide the proof of Theorem \ref{theorem:blow-up}.  First, we  prove the  quantitative assessment (i) of the exponential growth of $x(t)$.

 \vspace*{0.5cm}

 \begin{proposition}\label{proposition:expgr}
 Assume
 \begin{eqnarray}
 (x(0))^{1/2}=|u_0(0)|&>&1,\nonumber\\
 |u_{n\neq 0}(0)|&\le& 1,\nonumber\\
 y(0)&<&0.\nonumber
 \end{eqnarray}

 Then the solutions $x(t)\in C^1([0,T_{max});\mathbb{R}_+)$  grow exponentially fast according to
 \begin{eqnarray}
 x(t)&\ge& 1+ \left(x(0)-1\right)\exp\left(2|y(0)|t \right).\nonumber
\end{eqnarray}
 \end{proposition}

 \vspace*{0.3cm}

 \begin{proof}
 We have
 \begin{eqnarray}
  \frac{dx}{dt}&=&
  =2y\left(1-x\right).\label{eq:u0bu}
 \end{eqnarray}

 Integrating (\ref{eq:neighbors}) gives
 \begin{eqnarray}
  y(t)&=&y(0)\nonumber\\
  &+&\int_0^t\left(|(u_1(\tau)+u_{-1}(\tau)|^2(1-x(\tau)) \right.
  \nonumber\\
  &-&(1-|u_1(\tau)|^2)\left[x(\tau)+Re\left(\overline{u}_{2}(\tau)u_0(\tau)\right)\right]\nonumber\\
 &-&\left.\left.(1-|u_{-1}(\tau)|^2)\left[x(\tau)+Re\left(\overline{u}_{-2}(\tau)u_0(\tau)\right)\right]
  \right)\right)d\tau.\label{eq:integral}
 \end{eqnarray}

 Combining (\ref{eq:u0bu}) and (\ref{eq:integral}), we
 obtain
 \begin{eqnarray}
  \frac{dx}{dt}&=&\left\{2y(0)+2\left[\int_0^t\left(|(u_1(\tau)+u_{-1}(\tau)|^2(1-x(\tau))\right.\right.\right.\nonumber\\
  &-&\left.(1-|u_1(\tau)|^2)\left[x(\tau)+Re\left(\overline{u}_{2}(\tau)u_0(\tau)\right)\right)\right]\nonumber\\
 &-&\left.\left.\left.(1-|u_{-1}(\tau)|^2)\left[x(\tau)+Re\left(\overline{u}_{-2}(\tau)u_0(\tau)\right)\right]
  \right)d\tau\right]\right\}(1-x(t)).\label{eq:u01}
 \end{eqnarray}

\vspace*{0.3cm}

 Since the value of the integral on the right side of (\ref{eq:u01}) is negative its product with $(1-x)<0$ is positive, and we bound from below
 \begin{equation}
  \frac{d}{dt}x(t)\ge 2y(0)(1-x(t)).\nonumber
 \end{equation}

 Upon integration of the latter differential inequality we obtain
 \begin{equation}
  x(t)\ge 1+ \left(x(0)-1\right)\exp\left(2|y(0)|t \right),\,\,\,0\le t<T_{max},\nonumber
 \end{equation}
 which is claim (\ref{eq:claimgrowth}).
 \end{proof}


With the next Lemma we establish that the solution curve $y(t)$ is exclusively concave.

\begin{lemma}\label{lemma:alternative1}
 Assume
\begin{eqnarray}
(x(0))^{1/2}=|u_0(0)|&>&1,\nonumber\\
|u_{\pm 1}(0)|&\le& 1,\nonumber\\
y(0)&<&0.\nonumber
\end{eqnarray}

 There holds $\ddot{y}(t)<0$ for $0\le t<T_{max}$, and if $T_{max}=\infty$, then $\lim_{t\rightarrow \infty}\dot{y}(t)=\lim_{t\rightarrow \infty}y(t)=-\infty$.
\end{lemma}

\begin{proof}
A change of sign of $\ddot{y}(t)$ goes along with the existence of an inflection point of $y(t)$.
According to Proposition \ref{proposition:inflzero}, $y(t)$ has an  inflection point at $t_i$, if and only if it  possesses a zero there. However,  for $y(0)<0$ the solution $y(0)$ stays negative all the time because $\dot{y}(t)<0$ for $0\le t<T_{max}$. Therefore, $y(t)$ cannot have an inflection point.
From Lemma \ref{lemma:ddotypos} we know that then $\ddot{y}(t)<0$ for $0\le t <T_{max}$.
\\
Concavity of $y(t)$ means that $\dot{y}(t_2)<\dot{y}(t_1)<0$ for $0\le t_1<t_2<T_{max}$ and $y(t)<y(0)+\dot{y}(0)t<0$ for $0\le t <T_{max}$.  Thus, if $T_{max}=\infty$, then $\lim_{t\rightarrow \infty}\dot{y}(t)=\lim_{t\rightarrow \infty}y(t)=-\infty$.
\end{proof}

\vspace*{0.3cm}

{\it Claim:} $k=\inf_{0\le t \le T_{max}}|u_1(t)+u_{-1}(t)|>0$.

{\it Proof:} Using polar coordinates $u_n=r_n\exp(i \theta_n)$, we have
\begin{eqnarray}
 y&=&Im((u_1+u_{-1})\overline{u}_0)=r_0\left(r_1\sin(\theta_1-\theta_0)+r_{-1} \sin(\theta_{-1}-\theta_0)\right),\nonumber\\
 |u_{n+1}+u_{n-1}|&=&\left[ (r_1\cos \theta_1+r_{-1}\cos\theta_{-1})^2+ (r_1\sin \theta_1+r_{-1}\sin\theta_{-1})^2\right]^{1/2}.\nonumber
\end{eqnarray}

Suppose there is $t_0\in [0,T_{max})$ such that $|u_{n+1}(t_0)+u_{n-1}(t_0)|=0$. This implies
\begin{equation}
 r_1(t_0)\cos \theta_1(t_0)+r_{-1}(t_0)\cos\theta_{-1}(t_0)=0,\label{eq:cos1}
\end{equation}
and
\begin{equation}
 r_1(t_0)\sin \theta_1(t_0)+r_{-1}(t_0)\sin\theta_{-1}(t_0)=0.\label{eq:sin1}
\end{equation}
From (\ref{eq:cos1}) and (\ref{eq:sin1}) we get
\begin{equation}
 r_1(t_0)\cos\theta_1(t_0)=-r_{-1}(t_0)\cos\theta_{-1}(t_0),\label{eq:cos2}
\end{equation}
and
\begin{equation}
 r_1(t_0)\sin\theta_1(t_0)=-r_{-1}(t_0)\sin\theta_{-1}(t_0),\label{eq:sin2}
\end{equation}
respectively.

Furthermore, facilitating addition theorems one obtains
\begin{eqnarray}
 y&=&r_0\left(r_1\sin(\theta_1-\theta_0)+r_{-1} \sin(\theta_{-1}-\theta_0)\right)\nonumber\\
&=&r_0\left[r_1\left(\sin\theta_1 \cos\theta_0- \cos\theta_1 \sin\theta_0\right)+r_{-1}\left(\sin\theta_{-1} \cos\theta_0- \cos\theta_{-1} \sin\theta_0\right)\right]\nonumber\\
&\stackrel{(\ref{eq:cos2}),(\ref{eq:sin2})}{=}&r_0r_{-1}\left[-\sin\theta_{-1}\cos\theta_0+ \cos\theta_{-1}\sin\theta_0+\sin\theta_{-1}\cos\theta_0-\cos\theta_{-1}\sin\theta_0\right]=0,\nonumber
 \end{eqnarray}
contradicting the fact that $y(t)<0$ for $0\le t<T_{max}$. Conclusively,
$k=\inf_{0\le t\le T_{max}}|u_1(t)+u_{-1}(t)|>0$.

\vspace*{0.5cm}

Our proof of assertions (ii) and (iii) in  Theorem \ref{theorem:blow-up} is based on the argument that  the Cauchy problem $\dot{y}(t)=y(t)$, $y(0)<0$, possesses a unique  solution $y\in C^1([0,T_{max});\mathbb{R}_-)$.
Due to (\ref{eq:neighbors}) this corresponds with
the existence of a unique solution $G\in C(\mathbb{C}^5\times [0,T_{max});\mathbb{R}_-)$ of
\begin{equation}
  G(t)=y(0)+\int_0^tG (\tau)d\tau,\label{eq:fpe1}
 \end{equation}
where
\begin{eqnarray}
 G&=&G(u_{\pm 1},u_0,u_{\pm 2})=2\left(|u_1+u_{-1}|^2 (1-|u_0|^2) -(1-|u_1|^2)\left[|u_0|^2+Re\left(\overline{u}_{2}u_0\right)\right]\right.\nonumber\\
&-&\left.(1-|u_{-1}|^2)\left[|u_0|^2+Re\left(\overline{u}_{-2}u_0\right)\right]\right).\label{eq:G1}
\end{eqnarray}
The following proposition verifies  the existence of  a local unique solution to  (\ref{eq:fpe1}).

\vspace*{0.3cm}

\begin{proposition}\label{proposition:fpe1}
 Assume
\begin{eqnarray}
(x(0))^{1/2}=|u_0(0)|&>&1,\nonumber\\
|u_{n\pm  1}(0)|&\le& 1,\nonumber\\
|u_{n\pm  2}(0)|&\le& 1,\nonumber\\
y(0)=y_0&<&0.\nonumber
\end{eqnarray}

Let
\begin{equation}
r_0(0) \le \frac{1}{2}\left(1+\left(A_0^2 +4\right)^{1/2}\right),\nonumber
\end{equation}
where $A_0=r_1(0)\sin(\theta_0(0)-\theta_1(0))+ r_{-1}(0)\sin(\theta_0(0)-\theta_{-1}(0))$ and $u_{n}=r_{n}\sin\theta_{n}$.

The equation
 \begin{equation}
  G(t)=y_0+\int_0^tG(\tau)d\tau,\nonumber
 \end{equation}
  possesses a unique (local) solution $G(u_{\pm 1}(t),u_0(t),u_{\pm 2}(t))\in C(\mathbb{C}^5\times [0,T];\mathbb{R}_-)$.
\end{proposition}


\vspace*{0.3cm}

\begin{proof}

Setting $F=-1/G>0$, we cast Eq.\,(\ref{eq:fpe1}) in the form
\begin{equation}
 F(t)=\frac{1}{-y_0+\int_0^t F^{-1}(\tau)d\tau}.\nonumber
\end{equation}

We introduce the Banach space
\begin{eqnarray}
 X&=&\left\{F\in C(\mathbb{C}^5\times [0,T];\mathbb{R}_+)\,:\,
 F=F(u_{\pm 1},u_0,u_{\pm 2}),|u_0(t)|\ge |u_0(0)|, \right.\nonumber\\
 &&\left.
 |u_{\pm 1}(t)|\le  1,\,\,|u_{\pm 2}(t)|\le 1
  \right\},\nonumber
\end{eqnarray}
 with  norm
\begin{equation}
 \left\|F \right\|_X=\max_{0\le t \le T}|F(t)|.\nonumber
\end{equation}

We define the map $\Lambda:\,C(\mathbb{C}^5\times [0,T];\mathbb{R}_+)  \mapsto\,C(\mathbb{C}^5\times [0,T];\mathbb{R}_+)$ as
\begin{equation}
 \Lambda[F](t)=\frac{1}{-y_0+\int_0^tF^{-1}(\tau)d\tau},\nonumber
\end{equation}
and prove that it is a contraction map on $[0,T]$.

  Regarding the size of $F$ in $X$,
  using the relations $|u_0(t)|\ge |u_0(0)|$, $|u_{\pm 1}(t)|\le 1$ and $|u_{\pm 2}(t)|\le 1$, and the fact that $\inf_{0\le t \le T_{max}}|u_1(t)+u_{-1}(t)|>0$,
  we  bound:
 \begin{eqnarray}
  \left\| F\right\|_X&=&\max_{0\le t\le T}|F(t)|\nonumber\\
  &=&\max_{0\le t\le T}\frac{|u_1(t)+u_{-1}(t)|^2}{ |u_0(t)|^2-1 +\frac{(1-|u_1(t)|^2)\left[|u_0(t)|^2+Re\left(\overline{u}_{2(t)}u_0(t)\right)\right]+(1-|u_{-1}(t)|^2)\left[|u_0(t)|^2+Re\left(\overline{u}_{-2}(t)u_0(t)\right)\right]}{|u_1(t)+u_{-1}(t)|^2}}\nonumber\\
  &\le& \frac{4}{|u_0(0)|^2-1}.\nonumber
  \end{eqnarray}

Let
\begin{equation}
 R=\frac{4}{|u_0(0)|^2-1}.\nonumber
\end{equation}
We consider the ball
\begin{equation}
 B_R=\left\{ F\in X\,:\,||F||_X\le R)
 \right\}.\nonumber
\end{equation}

In order that $\Lambda(F)\subseteq B_R$,
the inequality
\begin{equation}
\max_{0\le t \le T}\frac{1}{-y_0+\int_0^tF^{-1}(\tau)d\tau}\le \frac{4}{|u_0(0)|^2-1},\label{eq:inball1}
\end{equation}
needs to be fulfilled. The relation (\ref{eq:inball1}) is sufficiently satisfied if
\begin{equation}
\frac{1}{-y_0}\le \frac{4}{|u_0(0)|^2-1},\nonumber
\end{equation}
amounting to the quadratic in $r_0(0)=|u_0(0)|$ equation
\begin{equation}
 r_0^2(0)-1\le -4y_0=4r_0(0)\left(r_1(0)\sin(\theta_0(0)-\theta_1(0))+ r_{-1}(0)\sin(\theta_0(0)-\theta_{-1}(0))\right),\nonumber
\end{equation}
which requires
\begin{equation}
 r_0(0)\le \frac{1}{2}\left(1+\left(A_0^2 +4\right)^{1/2}\right),\nonumber
\end{equation}
where $A_0=r_1(0)\sin(\theta_0(0)-\theta_1(0))+ r_{-1}(0)\sin(\theta_0(0)-\theta_{-1}(0))$.

To assure that $\Lambda$ is a contraction we consider
\begin{eqnarray}
 \left\|\Lambda(F_1)- \Lambda (F_2) \right\|_X&=&\max_{0\le t\le T}\left|\int_0^T F_1(\tau) -\int_0^TF_2(\tau)\right|\nonumber\\
 &=&\max_{0\le t\le T}\left|\int_0^T\left(F_1(\tau) -F_2(\tau)\right)d\tau\right|\nonumber\\
 &\le &\max_{0\le t\le T}\left|F_1(t) -F_2(t) \right|\cdot T
\nonumber\\
&=&\left\|F_1-F_2 \right\|_X\cdot T.\nonumber
\end{eqnarray}
If $T<1$, then $\Lambda$ is a contraction map. Hence,  by Banach's fixed point theorem the fixed point equation $F=\Lambda(F)$ possesses a unique fixed point solution in $B_R$.

\end{proof}

\begin{corollary}\label{corollary:expsolution}
Since  equation (\ref{eq:fpe1}) possesses a unique local in time solution, so does
the equation
\begin{equation}
  \dot{y}(t)=y(t),\,\,\,0\le t\le T<1.\nonumber
 \end{equation}

Integrating over the interval $0\le T<1$ gives
\begin{eqnarray}
 y(t)=y(0)\exp(T),\nonumber
\end{eqnarray}
and in a  standard manner the domain of
existence can be extended up to the interval  $[0,T_{max})$.
\end{corollary}

\vspace*{0.3cm}

The next step for our proofs of   assertions (ii) and (iii) in Theorem \ref{theorem:blow-up}, consist in  showing that there exist $y(0),\dot{y}(0)$ satisfying the inequalities  $\dot{y}(0)>y(0)$ and $\dot{y}(0)<y(0)$, respectively.

\vspace*{0.3cm}

\begin{lemma}
Let the assumptions of Proposition \ref{proposition:fpe1} hold.
 The sets
 \begin{eqnarray}
  {\mathcal{S}_<}&:=& \left\{ \left(y(0),\dot{y}(0)\right)\in \mathbb{R}^2_{-}: y(0)<\dot{y}(0)\right\}\nonumber\\
   {\mathcal{S}_>}&:=& \left\{\left(y(0),\dot{y}(0)\right)\in \mathbb{R}^2_{-}: y(0)>\dot{y}(0) \right\}\nonumber
 \end{eqnarray}
 are nonempty.
\end{lemma}

\begin{proof}
 It can be readily seen that  the inequality $y(0)>\dot{y}(0)$
is  satisfied if  $|u_0(0)|$ is {\it sufficiently large}. In fact,
using the estimate
\begin{equation}
 |Im((u_1(0)+u_{-1}(0))\overline{u}_0(0))|\le 4|u_0(0)|,\nonumber
\end{equation}
then, in order that
\begin{eqnarray}
-y(0)&=&-Im((u_1(0)+u_{-1}(0))\overline{u}_0(0))\nonumber\\
&<&-\dot{y}(0)=|u_1(0)+u_{-1}(0)|^2 (|u_0(0)|^2-1) +(1-|u_1(0)|^2)\left[|u_0(0)|^2+Re\left(\overline{u}_{2}(0)u_0(0)\right)\right]\nonumber\\
&+&(1-|u_{-1}(0)|^2)\left[|u_0(0)|^2+Re\left(\overline{u}_{-2}(0)u_0(0)\right)\right]\nonumber
\end{eqnarray}
holds,
it suffices that
\begin{equation}
4|u_0(0)|< (|u_0(0)|^2-1)|u_1(0)+u_{-1}(0)|^2,\label{eq:u0over1}
\end{equation}
holds.
For  overcritical $|u_0(0)|$, fulfilling the constraint
\begin{equation}
 |u_0(0)|>\frac{2}{|u_1(0)+u_{-1}(0)|^2}+\left( \frac{4}{|u_1(0)+u_{-1}(0)|^4}+1\right)^{1/2}
\end{equation}
the inequality (\ref{eq:u0over1}) is satisfied.
Hence, $\mathcal{S}_<$ is nonempty.

\vspace*{0.3cm}

On the other hand, the inequality $ y(0)<\dot{y}(0)$
is  satisfied for  $1-|u_{\pm 1}(0)|^2$ and $|u_0(0)|^2-1$  {\it sufficiently small}.
Indeed, for any $0<\epsilon_0,\epsilon_{\pm 1}$, one can find initial data $u_0(0),u_{\pm 1}(0)$ such that
\begin{eqnarray}
 |u_0(0)|^2-1 &\le& \frac{\epsilon_0}{4},\nonumber\\
 1-|u_{\pm 1}(0)|^2 &\le& \frac{\epsilon_{\pm 1}}{1+\frac{\epsilon_0}{4}}.\nonumber
\end{eqnarray}
Then we estimate
\begin{eqnarray}
 -\dot{y}(0)&=&|u_1(0)+u_{-1}(0)|^2 (x(0)-1) +(1-|u_1(0)|^2)\left[x(0)+Re\left(\overline{u}_{2}(0)u_0(0)\right)\right]\nonumber\\
&-&(1-|u_{-1}(0)|^2)\left[x(0)+Re\left(\overline{u}_{-2}(0)u_0(0)\right)\right]\nonumber\\
&\le&\epsilon_0+\epsilon_1+\epsilon_{-1}\le 3\epsilon_M,\nonumber
\end{eqnarray}
where $\epsilon_M=\max\{\epsilon_{-1},\epsilon_0,\epsilon_1\}$.

Furthermore, regarding the size of $-y(0)$ we estimate
\begin{eqnarray}
 -y(0)&=&-Im\left((u_1(0)+u_{-1}(0))\overline{u}_0(0) \right)\nonumber\\
 &=& r_0(0)\left(r_1(0)\sin(\theta_0(0)-\theta_1(0))+r_{-1}(0)\sin(\theta_{0}(0)-\theta_{-1}(0)) \right)\nonumber\\
 &\ge& \left( 1+ \frac{\epsilon_{1}}{1+\frac{\epsilon_0}{4}}\right)^{1/2}\sin(\theta_0(0)-\theta_1(0))+\left( 1+ \frac{\epsilon_{-1}}{1+\frac{\epsilon_0}{4}}\right)^{1/2}\sin(\theta_{0}(0)-\theta_{-1}(0)).\nonumber
\end{eqnarray}
Obviously, then the initial phase differences $\theta_0(0)-\theta_{\pm 1}(0)$ can be chosen such that the relations
\begin{eqnarray}
 -\dot{y}(0)&\le& 3\epsilon_M<\left( 1+ \frac{\epsilon_{1}}{1+\frac{\epsilon_0}{4}}\right)^{1/2}\sin(\theta_1(0)-\theta_0(0))\nonumber\\
 &+&\left( 1+ \frac{\epsilon_{-1}}{1+\frac{\epsilon_0}{4}}\right)^{1/2}\sin(\theta_{-1}(0)-\theta_0(0))
 \le -y(0),\nonumber
\end{eqnarray}
hold. Hence, $\mathcal{S}_>$ is nonempty.
\end{proof}

\vspace*{0.3cm}

For our forthcoming argumentation it is useful to follow  the motion of the point $(y(t),\dot{y}(t))\in \mathbb{R}^2_{-}$, attributed to the solution at a fixed time $t$, in the $y-\dot{y}-$plane.
 The initial data $(y(0),\dot{y}(0))$ and the points $(y(t),\dot{y}(t))$  lie in the third   quadrant.
The line $y=\dot{y}$, belonging to  the  solution of $\dot{y}(t)=y(t)$ with  $y(0)=\dot{y}(0)$, i.e. $y(t)=y(0)\exp(t)$,
 represents a separatrix. That is, solutions to initial data $y(0)<\dot{y}(0)$ lie above the line $y=\dot{y}$, and are characterized by $y(t)>y(0)\exp(t)$, whereas solutions to initial data  $y(0)>\dot{y}(0)$ lie below the line $y=\dot{y}$ so that there holds $y(t)<y(0)\exp(t)$.

In conclusion, for initial data satisfying $y_0>\dot{y}_0$, $y(t)$ is bounded from above by the exponential function $y_0\exp(t)$. Therefore, according to
\begin{equation}
 \frac{d\ln(x(t)-1)}{dt}=-2y(t)\le 2|y_0|\exp(t),\nonumber
\end{equation}
$x(t)$ exists globally, i.e. $T_{max}=\infty$. Furthermore,  by the already proven exponential lower bound $x(t)\ge 1+(x_0-1)\exp(2|y_0|t)$, one has
\begin{equation}
 \lim_{t\rightarrow \infty}x(t)=\infty,\nonumber
\end{equation}
finishing the proof of assertion (ii) in Theorem \ref{theorem:blow-up}.

\vspace*{0.3cm}

Finally, we prove under the assumption $y_0<\dot{y}_0$, that is when $y(t)>y_0\exp(t)$, the remaining assertion (iii)  of Theorem \ref{theorem:blow-up} concerning the occurrence of blow-up in finite time. To this end we derive from the equation
\begin{equation}
 \frac{dx}{dt}=2y\left(1-x\right),\nonumber
\end{equation}
after some straightforward algebra the equation,
 \begin{eqnarray}
\frac{1}{(x-1)^{1/6}}  \frac{d}{dt}\frac{1}{(x-1)^{1/6}}&=&\frac{1}{3}\frac{y}{(x-1)^{1/3}}.\nonumber
 \end{eqnarray}

 Integration gives
 \begin{eqnarray}
 \frac{1}{(x(t)-1)^{1/3}}&=&\frac{1}{(x(0)-1)^{1/3}}+\frac{1}{3}\int_0^t \frac{y(\tau)}{(x(\tau)-1)^{1/3}}d\tau
 \label{eq:1overx}.
 \end{eqnarray}

 We bound the integrand on the right side of (\ref{eq:1overx}) as
\begin{eqnarray}
 \frac{|y(t)|}{(x(t)-1)^{1/3}}\le k\frac{|u_0(t)|}{(|u_0(t)|^2-1)^{1/3}}\sim |u_0(t)|^{2/3},\nonumber
\end{eqnarray}
where
\begin{equation}
k= \inf_{0\le \tau \le t}|u_1(\tau)+u_{-1}(\tau)|.\nonumber
\end{equation}

The  continuous function $|u_1(\tau)+u_{-1}(\tau)|$ attains its  infimum $k$ on the interval $[0,t]$. Crucially, as verified above, $k>0$.

\vspace*{0.3cm}

Most importantly $|u_0(t)|$ grows by (\ref{eq:claimgrowth}) (at least) exponentially in time and $y(t)>y(0)\exp(t)$. Therefore,  the right side of (\ref{eq:1overx}) becomes zero at a time $T_{max}<\infty$ and the solutions $x(t)$ blow up in finite time concluding the proof of Theorem \ref{theorem:blow-up}.

\vspace*{0.3cm}

\begin{remark}
Whether the solution to initial data  $|u_0(0)|>1$ blows up in finite time, depends  merely on the initial state of its immediate neighbors regardless of the initial data of the remaining sites.
In fact, by Theorem \ref{theorem:blow-up} the solution $u_0(t)$ is singular provided the conditions $y(0)<0$ and $\dot{y}(0)>y(0)$  are met.
Even if the units at sites $\pm 1$ are stationary, $|u_{m\pm 1}(0)|=|u_{m\pm 1}|=1$, appropriate initial values of the phase relations such that $y(0)<0$ and $\ddot{y}(0)<0$,  guarantee blow-up in finite time \cite{preprint}.
\end{remark}


\vspace*{0.5cm}

\section{Proof of Theorem \ref{theorem:alternative}}\label{section:alternative}

This section deals with the proof of Theorem \ref{theorem:alternative}   in relation to the dynamics of $x(t)$ when   $y(0)>0$.

\vspace*{0.3cm}

The first step consists in  establishing that the Cauchy problem $\dot{y}(t)=-y(t)$, $y(0)>0$, possesses a unique global solution $y\in C^1([0,\infty);\mathbb{R}_+)$.
By Eq.\,(\ref{eq:neighbors}) this is equivalent to
the existence of a unique global solution $G\in C(\mathbb{C}^5\times [0,\infty);\mathbb{R}_-)$ of
\begin{equation}
  G(t)=-y(0)-\int_0^tG (\tau)d\tau,\label{eq:fpe}
 \end{equation}
with $G$ determined by (\ref{eq:G1}).

The existence of a local unique solution to  (\ref{eq:fpe}) is the subject of the next proposition.

\vspace*{0.3cm}

\begin{proposition}\label{proposition:fpe}
 Assume
\begin{eqnarray}
(x(0))^{1/2}=|u_0(0)|&>&1,\nonumber\\
|u_{n\pm  1}(0)|&\le& 1,\nonumber\\
|u_{n\pm  2}(0)|&\le& 1,\nonumber\\
y(0)=y_0&>&0.\nonumber
\end{eqnarray}

The equation
 \begin{equation}
  G(t)=-y_0-\int_0^tG (\tau)d\tau,\nonumber
 \end{equation}
  possesses a unique (local) solution $G(u_{\pm 1}(t),u_0(t),u_{\pm 2}(t))\in C(\mathbb{C}^5\times [0,T];\mathbb{R}_-)$.
\end{proposition}

\vspace*{0.3cm}

\begin{proof}

We consider the Banach space
\begin{eqnarray}
 X&=&\left\{F\in C(\mathbb{C}^5\times [0,T];\mathbb{R}_-)\,:\,
 F=F(u_{\pm 1},u_0,u_{\pm 2}),|u_0(t)|\le |u_0(0)|, \right.\nonumber\\
 &&\left.
 |u_{\pm 1}(t)|\le  1,\,\,|u_{\pm 2}(t)|\le 1
  \right\},\nonumber
\end{eqnarray}
equipped with the norm
\begin{equation}
 \left\|F \right\|_X=\max_{0\le t \le T}|F(t)|.\nonumber
\end{equation}

We define the map $\Gamma:\,C(\mathbb{C}^5\times [0,T];\mathbb{R}_-)  \mapsto\,C(\mathbb{C}^5\times [0,T];\mathbb{R}_-)$ as
\begin{equation}
 \Gamma[G](t)=-y_0-\int_0^tG (\tau)d\tau,\label{eq:mapgamma}
\end{equation}
and prove that it is a contraction map on $[0,T]$.

For $G=G(u_{\pm 1},u_0,u_{\pm 2})$, exploiting the constraints $|u_0(t)|^2-1\le |u_0(0)|^2-1$, $|u_{\pm 1}(t)|\le 1$ and $|u_{\pm 2}(t)|\le 1$
we estimate,
\begin{eqnarray}
|G(u_{\pm 1},u_0,u_{\pm 2})|&=&\left||u_1+u_{-1}|^2 (1-x) -(1-|u_1|^2)\left[x+Re\left(\overline{u}_{2}u_0\right)\right]\right.\nonumber\\
&-&\left.(1-|u_{-1}|^2)\left[x+Re\left(\overline{u}_{-2}u_0\right)\right]\right|\nonumber\\
  &\le&4(x-1)+2(2-(|{u}_{1}|^2+|{u}_{-1}|^2))x\le 8x.\label{eq:Gest}
\end{eqnarray}

 We  bound the size of $G$ in $X$:
 \begin{eqnarray}
  \left\| G\right\|_X&=&\max_{0\le t\le T}|G(t)|\stackrel{(\ref{eq:Gest})}{\le} 8\max_{0\le t\le T} x(t)\nonumber\\
 &\le& 8x(0):=8x_0.\label{eq:normG}
  \end{eqnarray}

Let
\begin{equation}
 R=8x(0).\label{eq:radiusball}
\end{equation}
We consider the ball
\begin{equation}
 B_R=\left\{ F\in X\,:\,||F||_X\le R)
 \right\}.\nonumber
\end{equation}

In order that $-y_0-\int_0^TG(\tau)d\tau<0$
and $\Gamma(G)\subset B_R$,
the inequalities
\begin{eqnarray}
-\int_0^TG(\tau)d\tau&<&y_0,\label{eq:negative}\\
\max_{0\le t \le T}\left|y_0+\int_0^tG(\tau)d\tau \right|&\le& 8x(0),\label{eq:inball}
\end{eqnarray}
have to be satisfied.
Concerning the term on the left side of (\ref{eq:negative}) we derive the estimate
\begin{eqnarray}
 \left| \int_0^tG (\tau)d\tau\right|&\le&\int_0^t \left| G (\tau)\right|d\tau \le 8\int_0^t \left| x (\tau)\right|d\tau\nonumber\\
 &\le& 8x(0)\int_0^t d\tau\nonumber\\
 &\le& 8x(0)t.\nonumber
\end{eqnarray}
Then for
\begin{equation}
 T\le \frac{y_0}{8x_0},
\end{equation}
 the relations (\ref{eq:negative}) and (\ref{eq:inball}) are valid.

To establish that $\Gamma$ is a contraction we consider
\begin{eqnarray}
 \left\|\Gamma(G_1)-\Gamma (G_2) \right\|_X&=&\max_{0\le t\le T}\left|\int_0^T G_1(\tau) -\int_0^TG_2(\tau)\right|\nonumber\\
 &=&\max_{0\le t\le T}\left|\int_0^T\left(G_1(\tau) -G_2(\tau)\right)d\tau\right|\nonumber\\
 &\le &\max_{0\le t\le T}\left|G_1(t) -G_2(t) \right|\cdot T
\nonumber\\
&=&\left\|G_1-G_2 \right\|_X\cdot T.\nonumber
\end{eqnarray}
If $T<1$, then $\Gamma$ is a contraction map. Note that $y_0\le 4x_0$. Taking $T=y_0/(8x_0)<1$ we conclude  that by Banach's fixed point theorem the fixed point equation $G=\Gamma(G)$ possesses a unique fixed point solution in $B_R$.

\end{proof}

\begin{corollary}
On the grounds of the existence of a unique solution to equation (\ref{eq:fpe}), the equation
\begin{equation}
  \dot{y}(t)=-y(t),\nonumber
 \end{equation}
possesses a unique local in time solution.

Time integration yields for $0\le t<y_0/(8x_0)$ the solution
\begin{eqnarray}
 y(t)=y(0)\exp(-t),\nonumber
\end{eqnarray}
whose domain of existence can be extended to the half-line $\mathbb{R}_+$.
Integrating the equation
\begin{equation}
 \frac{d}{dt}\ln(x(t)-1)=-2y(t)=-2y_0\exp(-t),
\end{equation}
results in
\begin{equation}
 x(t)\le 1+\left(x_0-1\right)\exp\left[2y_0\left(\exp(-t)-1 \right) \right]\le x_0,\nonumber
\end{equation}
vindicating the imposed constraint on $x(t)$ in our choice of  the functional space $X$ above.
\end{corollary}

Before we proceed with prove the validity of our statements in Remark \ref{remark:alternative} that  $\dot{y}(t)$  either (i) attains its global maximum at some time $t=t_0$ or (ii) $T_{max}=\infty$ and $\lim_{t\rightarrow \infty}\dot{y}(t)=0^-$,
we need to show that there exist initial data satisfying the inequalities  $\dot{y}(0)>y(0)$ and $\dot{y}(0)<y(0)$, respectively.

\vspace*{0.3cm}

\begin{lemma}
Let the assumptions of Proposition \ref{proposition:fpe} hold.
 The sets
 \begin{eqnarray}
  {\mathcal{S}_<}&:=& \left\{ \left(y(0),\dot{y}(0)\right)\in \mathbb{R}_+\times \mathbb{R}_-: y(0)<-\dot{y}(0)\right\}\nonumber\\
   {\mathcal{S}_>}&:=& \left\{\left(y(0),\dot{y}(0)\right)\in \mathbb{R}_+\times \mathbb{R}_-: y(0)>-\dot{y}(0) \right\}\nonumber
 \end{eqnarray}
 are nonempty.
\end{lemma}

\begin{proof}
 It can be readily seen that  the inequality $ y(0)<-\dot{y}(0)$
is  satisfied if  $|u_0(0)|$ is {\it sufficiently large}. In fact,
using the estimate
\begin{equation}
 |Im((u_1(0)+u_{-1}(0))\overline{u}_0(0))|\le 4|u_0(0)|,\nonumber
\end{equation}
then, in order that
\begin{eqnarray}
y(0)&=&Im((u_1(0)+u_{-1}(0))\overline{u}_0(0))\nonumber\\
&<&-\dot{y}(0)=|u_1(0)+u_{-1}(0)|^2 (|u_0(0)|^2-1) +(1-|u_1(0)|^2)\left[|u_0(0)|^2+Re\left(\overline{u}_{2}(0)u_0(0)\right)\right]\nonumber\\
&+&(1-|u_{-1}(0)|^2)\left[|u_0(0)|^2+Re\left(\overline{u}_{-2}(0)u_0(0)\right)\right]\nonumber
\end{eqnarray}
holds,
it suffices that
\begin{equation}
4|u_0(0)|< (|u_0(0)|^2-1)|u_1(0)+u_{-1}(0)|^2,\label{eq:u0over}
\end{equation}
holds.
For  overcritical $|u_0(0)|$, fulfilling the constraint
\begin{equation}
 |u_0(0)|>\frac{2}{|u_1(0)+u_{-1}(0)|^2}+\left( \frac{4}{|u_1(0)+u_{-1}(0)|^4}+1\right)^{1/2}
\end{equation}
the inequality (\ref{eq:u0over}) is satisfied.
Hence, $\mathcal{S}$ is nonempty.

\vspace*{0.3cm}

On the other hand, the inequality $ y(0)>-\dot{y}(0)$
is  satisfied for  $1-|u_{\pm 1}(0)|^2$ and $|u_0(0)|^2-1$  {\it sufficiently small}.
Indeed, for any $0<\epsilon_0,\epsilon_{\pm 1}$, one can find initial data $u_0(0),u_{\pm 1}(0)$ such that
\begin{eqnarray}
 |u_0(0)|^2-1 &\le& \frac{\epsilon_0}{4},\nonumber\\
 1-|u_{\pm 1}(0)|^2 &\le& \frac{\epsilon_{\pm 1}}{1+\frac{\epsilon_0}{4}}.\nonumber
\end{eqnarray}
Then we estimate
\begin{eqnarray}
 -\dot{y}(0)&=&|u_1(0)+u_{-1}(0)|^2 (x(0)-1) +(1-|u_1(0)|^2)\left[x(0)+Re\left(\overline{u}_{2}(0)u_0(0)\right)\right]\nonumber\\
&-&(1-|u_{-1}(0)|^2)\left[x(0)+Re\left(\overline{u}_{-2}(0)u_0(0)\right)\right]\nonumber\\
&\le&\epsilon_0+\epsilon_1+\epsilon_{-1}\le 3\epsilon_M,\nonumber
\end{eqnarray}
where $\epsilon_M=\max\{\epsilon_{-1},\epsilon_0,\epsilon_1\}$.

Furthermore, regarding $y(0)$ we estimate
\begin{eqnarray}
 y(0)&=&Im\left((u_1(0)+u_{-1}(0))\overline{u}_0(0) \right)\nonumber\\
 &=& r_0(0)\left(r_1(0)\sin(\theta_1(0)-\theta_0(0))+r_{-1}(0)\sin(\theta_{-1}(0)-\theta_0(0)) \right)\nonumber\\
 &\ge& \left( 1+ \frac{\epsilon_{1}}{1+\frac{\epsilon_0}{4}}\right)^{1/2}\sin(\theta_1(0)-\theta_0(0))+\left( 1+ \frac{\epsilon_{-1}}{1+\frac{\epsilon_0}{4}}\right)^{1/2}\sin(\theta_{-1}(0)-\theta_0(0)).\nonumber
\end{eqnarray}
Obviously, then $\theta_{\pm 1}(0)-\theta_0(0)$ can be chosen such that the relations
\begin{eqnarray}
 -\dot{y}(0)&\le& 3\epsilon_M<\left( 1+ \frac{\epsilon_{1}}{1+\frac{\epsilon_0}{4}}\right)^{1/2}\sin(\theta_1(0)-\theta_0(0))+\left( 1+ \frac{\epsilon_{-1}}{1+\frac{\epsilon_0}{4}}\right)^{1/2}\nonumber\\
 &\times&\sin(\theta_{-1}(0)-\theta_0(0)) \le y(0),\nonumber
\end{eqnarray}
hold. Hence, $\mathcal{S}_>$ is nonempty.
\end{proof}



\vspace*{0.5cm}

Now we can utilize the assertions of Proposition \ref{proposition:fpe} to prove the validity of our statements in Remark \ref{remark:alternative} that  $\dot{y}(t)$  either (i) attains its global maximum at some time $t=t_0$ or (ii) $T_{max}=\infty$ and $\lim_{t\rightarrow \infty}\dot{y}(t)=0^-$.

\begin{proposition}\label{proposition:alternative}
Let the assumptions of Proposition \ref{proposition:fpe} hold.

 \vspace*{0.25cm}

(i) For any initial data $y(0)<-\dot{y}(0)$, there is an associated $0<t_0<T_{max}$ such that $\dot{y}(t)$ attains its (global) maximum at $t_0$ and
 \begin{eqnarray}
 y(t)&>&y(0)>0\qquad {\text{for}}\,\,\,\,\,0<t<t_0,\nonumber\\
 y(t_0)&=&0,\nonumber\\
 y(t)&<&0 \qquad {\text{for}}\,\,\,\,\,t_0<t<T_{max}.\nonumber
 \end{eqnarray}

(ii) For any initial data satisfying $y(0)>-\dot{y}(0)>0$,
there holds
\begin{equation}
 y(t)>0,\,\,\,0\le t<\infty.\nonumber
\end{equation}

Further, the solutions $y(t)$ have the following properties:
 \begin{equation}
  \lim_{t\rightarrow \infty}y(t)=y_\infty>0,\,\,\,
 \lim_{t\rightarrow \infty}\dot{y}(t)=0^-,\nonumber
 \end{equation}
\end{proposition}

\vspace*{0.3cm}

\begin{proof}
It is illustrative to monitor the motion of the point $(y(t),\dot{y}(t))$, attributed to the solution at a fixed time $t$, in the $y-\dot{y}-$plane.
 The initial data $(y(0),\dot{y}(0))$ and the points $(y(t),\dot{y}(t))$ are positioned in the fourth  quadrant.
The line $y=-\dot{y}$, representing  the  solution of $\dot{y}(t)=-y(t)$ with  $y(0)=-\dot{y}(0)$, i.e. $y(t)=y(0)\exp(-t)$,
 constitutes a separatrix discerning between solutions to initial data $y(0)>-\dot{y}(0) \rightarrow y(t)>y(0)\exp(-t)$ (above the line $y=-\dot{y}$) and solutions to initial data  $y(0)<-\dot{y}(0) \rightarrow y(t)<y(0)\exp(-t)$ (below the line $y=-\dot{y}$).

Since for $0\le t_1<t_2<T_{max}$, one has
\begin{equation}
 \dot{y}(t)<0\Rightarrow y(t_2)<y(t_1),\nonumber
\end{equation}
$y(t)$ monotonically decreases  throughout time.

\vspace*{0.25cm}

(i)  By Proposition \ref{proposition:fpe}, the solutions are characterized by $y(t)<y(0)\exp(-t)$.
 Further, by Lemma \ref{lemma:ddotypos},  $\ddot{y}(0)>0$ and, reminding that $y(0)>0$, then as long as $y(t)>0$ there holds $\ddot{y}(t)>0$  implying that the derivative,
 $\dot{y}(t)$, increases as time goes on.

 That is, in the $y-\dot{y}-$plane,
 the point $(y,\dot{y})$ moves, with progressing time, continuously  upwards in $\dot{y}-$direction and to the left in $y-$direction until it reaches the $\dot{y}-$axis at some time $t_0$, i.e. $y(t_0)=0$. Therefore, due to Proposition \ref{proposition:inflzero}, $y(t)$ possesses  an inflection point at $t_0$, meaning that  $\ddot{y}_0(t_0)=0$ so that $\dot{y}(t)$  attains its (global) maximum at $t_0$. Hence, afterwards, for $t_0<t<T_{max}$, there holds $y(t)<0$.
 This proves claim (i).

 \vspace*{0.25cm}

(ii) The solutions are characterized by $y(t)>y(0)\exp(-t)$  implying that $y(t)$ remains positive for all times. We also know that $y(t)$ decreases throughout time. Moreover,  due to $\dot{y}(t)<-y(0)\exp(-t)$,  $\dot{y}(t)$ decreases too.

That is, in the $y-\dot{y}-$plane,
the point $(y,\dot{y})$ moves, as time goes on, continuously  upwards in $\dot{y}-$direction and to the left in $y-$direction approaching asymptotically  the  $\dot{y}-$axis
at a value $y_{\infty}=y_{\infty}(y_0)$.
In conclusion,
\begin{eqnarray}
 \lim_{t\rightarrow \infty}y(t)&=&y_\infty>0,\nonumber\\
 \lim_{t\rightarrow \infty}\dot{y}(t)&=&0^-,\nonumber
\end{eqnarray}
and claim (ii) is proven.

\end{proof}

\vspace*{0.3cm}

The implications of Proposition  \ref{proposition:alternative} are as follows:
\\
\\
(i) For $t>t_0$   $y(t)$ is concave. Furthermore, when crossing the $\dot{y}-$axis at  $t=t_0$ in the $y-\dot{y}-$plane, the  solution curve enters the region below the line $y=\dot{y}$ (forming a separatrix) in the third quadrant i.e. $\dot{y}>y$, where it is bound to remain during its life span.  Hence,  the scenario (i) of Theorem  \ref{theorem:blow-up} takes place.
Therefore, $T_{max}<\infty$ and blow-up in finite time happens proving assertion (i)  of Theorem \ref{theorem:alternative}.
\\
\\
(ii) $y(t)\rightarrow 0^+$ as $t\rightarrow \infty$ is equivalent to permanent negative $\dot{x}(t)$  implying  $x(t)\rightarrow 1^+$ as $t\rightarrow \infty$.  That is,
the solutions exist globally.
\\
\\
Finally, with regard to the decay of $x(t)$ we integrate the equation
   \begin{equation}
    \frac{\dot{x}}{x-1}=\frac{d\ln(x-1)}{dt}=-2y,\nonumber
   \end{equation}
  to obtain
  \begin{eqnarray}
   x(t)&=&1+(x(0)-1)\exp\left(-2\int_0^ty(\tau)d\tau\right)\nonumber\\
   &=&1+(x(0)-1)\exp\left(-2\int_0^t \left( y(0)+G(\tau)\right)d\tau\right)\nonumber\\
   &\ge&1+(x(0)-1)\exp\left(-2 y(0)\cdot t\right),\nonumber
  \end{eqnarray}
  and we used that $G(t)<0$. This concludes the proof of assertion (ii) of Theorem \ref{theorem:alternative}.

\vspace*{0.3cm}

\begin{remark}\label{remark:delayed}
We underline that in comparison to the finite-time blow-up of $x(t)$ if $y(0)<0$ established with Theorem \ref{theorem:blow-up}, if $y(0)>0$, the blow-up in finite  time  may occur with a {\it delay} in time of at least the time span $t_0$ it takes that $y(t)$ turns negative.
\end{remark}

{99}

\end{document}